\documentclass[11pt]{amsart}
\usepackage{amsmath}
\usepackage{amsfonts}
\usepackage{amssymb}
\usepackage{mathrsfs}
\usepackage{amsthm}
\usepackage{comment}
\usepackage{chngcntr}
\counterwithout{equation}{section}
\usepackage{graphicx}
\usepackage[svgnames,dvipsnames]{xcolor}
\usepackage{float}
\usepackage{diagbox}  
\usepackage[normalem]{ulem}
\usepackage{mathtools}

\usepackage[all]{xy}         
\usepackage[pdfdisplaydoctitle=true,
            colorlinks=true,
            urlcolor=blue,
            citecolor=blue,
            linkcolor=blue,
            pdfstartview=FitH,
            pdfpagemode=UseNone,
            bookmarksnumbered=true]{hyperref}\usepackage{todonotes}
\usepackage[normalem]{ulem}
\usepackage[margin=1in]{geometry}
\usepackage{setspace}
\usepackage[caption = false]{subfig}
\usepackage{tikz}
\usepackage{tkz-euclide}

\usepackage{verbatim}

\usepackage{titlesec}
\titlespacing*{\section}
{0pt}{2ex plus 1ex minus .2ex}{2ex plus .2ex}
\titlespacing*{\subsection}
{0pt}{2ex plus 1ex minus .2ex}{2ex plus .2ex}
\titlespacing*{\subsubsection}
{0pt}{2ex plus 1ex minus .2ex}{1ex plus 0ex}
\titlespacing*{\paragraph}
{0pt}{0ex}{1ex plus 0ex}

\usepackage{multirow}
\usepackage{adjustbox}

\usepackage{multirow}
\usepackage{enumitem}
\setlist[itemize,1]{leftmargin=.15in,parsep=0in}
\setlist[enumerate,1]{leftmargin=.18in,parsep=0in}
\usepackage{comment}
\usepackage{titlesec}
\usepackage{csquotes}
\titleformat{\title}[block]{\Large\bfseries\filcenter}{}{1em}{}
\titleformat{\section}[block]{\raggedright\large\bfseries}{\thesection}{1em}{}
\titleformat{\subsection}[block]{\raggedright\normalfont\bfseries}{\thesubsection}{1em}{}
\titleformat{\subsubsection}[runin]{\raggedright\normalfont\itshape}{\thesubsubsection}{1em}{}

\titleformat*{\section}{\LARGE\bfseries}
\titleformat*{\subsection}{\Large\bfseries}
\titleformat*{\subsubsection}{\large\bfseries}
\titleformat*{\paragraph}{\large\bfseries}
\titleformat*{\subparagraph}{\large\bfseries}

\def\on{\operatorname}

\def\Inertia{(-\Delta)^p}

\def\vol{\on{vol}}

\DeclareMathOperator{\Jac}{Jac}

\newcommand{\Constanta}{C}
\newcommand{\convolve}{\star}
\newcommand{\kernie}{k}

\newcommand{\N}{\mathbb{N}}
\newcommand{\dd}{\,{\mathrm d}}
\newcommand{\db}{{\mathrm d}}

\theoremstyle{plain}
\newtheorem{theorem}{Theorem}
\newtheorem{lemma}[theorem]{Lemma}
\newtheorem{proposition}[theorem]{Proposition}

\newtheorem{remark}[theorem]{Remark}

\date{}

\title[Breakdown of smooth solutions to the subcritical, fractional EPDiff equation]{Breakdown of smooth solutions to the subcritical, fractional EPDiff equation} 

\author[M. Bauer]{Martin Bauer}
\address{Martin Bauer, Department of Mathematics, Florida State University, James Jay Love Building, 208, 1017 Academic Way, Tallahassee, FL 32306}
\email{mbauer2@fsu.edu}
\author[K. Habermann]{Karen Habermann}
\address{Karen Habermann, Department of Statistics, University of Warwick, Coventry, CV4 7AL, United Kingdom}
\email{karen.habermann@warwick.ac.uk}

\author[S.C. Preston]{Stephen C. Preston}
\address{Stephen C. Preston, Department of Mathematics,  Brooklyn College and CUNY Graduate Center, 1156 Ingersoll Hall, 2900 Bedford Avenue
Brooklyn, NY 11210-2889}
\email{Stephen.Preston@brooklyn.cuny.edu}

\author[J. Valletta]{Justin Valletta} 
\address{Justin Valletta, Department of Mathematics, Wake Forest University, Winston-Salem, NC., U.S.A.}
\email{valletj@wfu.edu}

\begin{document}
\tabcolsep 1pt

\maketitle

\begin{abstract}
We are interested in the study of smooth solutions to the EPDiff equation on $\mathbb R^n$ with 
non-integer order Sobolev inertia operator $(-\Delta)^p$. Our main result establishes existence of smooth initial conditions leading to finite time blowup for any real $p\in [1,\tfrac{n}{2}+1)$, thereby leading to the first proof of blowup for a wide-range of non-integer orders. 
\end{abstract}
\section{Introduction}
\paragraph{The EPDiff equation.} We are concerned with the family of non-linear PDEs, called EPDiff equations, which are given by
\begin{equation}\label{eq:EPDiff}
\Omega_t+\nabla_U \Omega+  (\nabla U)^T\Omega+\operatorname{div}(U)\Omega=0,\qquad \Omega=AU,
\end{equation}
where $U\colon [0,T)\times \mathbb R^n\to \mathbb R^n$ is a time-dependent vector field, $A$ is an $L^2$ symmetric, continuous linear operator, called the \textit{inertia operator}, and $\Omega$ is often regarded as the momentum. The EPDiff family was originally motivated by the need for a higher-dimensional description of shallow water waves~\cite{holm2005momentum}, see also~\cite{holm1998semidirect,misiolek1998shallow}. It arises as the geodesic equation of a right-invariant Riemannian metric on the group of diffeomorphisms, in the spirit of Arnold~\cite{arnold1966}. This further motivates the interest in this family of equations due to the fundamental role that right-invariant metrics on diffeomorphism groups play in template matching and shape analysis~\cite{dryden2016statistical,younes2019shapes,bauer2014overview}. In most applications, the metric is induced by the class of Sobolev inertia operators $A=(\sigma-\Delta)^p$ for a real $p\ge0$ and $\sigma\in\{0,1\}.$ In one-dimension, for example, these operators give rise to the classic fluid models: inviscid Burgers' equation, the modified Constantin--Lax--Majda equation~\cite{constantin1985simple,okamoto2008generalization}, the Hunter--Saxton equation~\cite{hunter1991dynamics}, and the Camassa--Holm equation~\cite{camassa1993integrable}. 

\paragraph{Previously established well-posedness results.} Significant work has been dedicated to establishing well-posedness results for the EPDiff equation. When the inertia operator is a pseudo-differential operator of order $2p$, local well-posedness has been shown for $p\ge\tfrac{1}{2}$, independent of the dimension $n$, see~\cite{gay2009well,misiolek2010fredholm,escher2014right,bauer2015local,bauer2020well,trouve2005local}. These results largely rely on the groundbreaking ideas of Ebin and Marsden~\cite{ebin1970groups}, who famously used the geometric picture of Arnold to prove local well-posedness for the incompressible Euler equations. Global well-posedness  has been shown for $p>\tfrac{n}{2}+1$, see e.g., the works of Escher, Kolev, Michor, Mumford, and others~\cite{bruveris2017completeness,escher2014geodesic,mumford2013euler,misiolek2010fredholm,bauer2015local,bauer2025regularity,ebin1970groups}. When $n=1$, global existence has been extended to the critical case $p=\frac{3}{2}=\frac{n}2+1$, see~\cite{preston2018euler,bauer2020geodesic}.

\paragraph{Previously established blowup results.} This leads to the question whether solutions to EPDiff equations break down when the order of the inertia operator is below the critical threshold $p=\tfrac{n}{2}+1.$ In dimension one, we have a complete characterization of both global existence and solution breakdown for integer-order Sobolev inertia operators, see~\cite{castro2010infinite,bauer2016geometric,preston2018euler,lenells2007hunter,bauer2014homogenous,yin2004structure,camassa1993integrable,constantin1998wave}. Breakdown in higher-dimensional cases were proved for $p=0$ in \cite{chae2012blow} and for $p=1$ in \cite{li2013euler} when $\sigma=1$. In the work \cite{bauer2024liouville}, we demonstrated breakdown for $p=2$ and $n\ge 3$ when $\sigma\in \{0,1\}$, while solutions are global for $p=2$ and $n=1$ when $\sigma=1$. To date, we do not know of breakdown in the case $\sigma=1$ for any other values of $p\le \tfrac{n}{2}+1$.
The homogeneous case $\sigma=0$ is easier since we have more explicit kernels.
In \cite{bauer2025breakdown}, we established breakdown for $A=(-\Delta)^p$ with $p<\tfrac{n}{2}+1$ being a positive integer.

\paragraph{Contributions of the article.} The purpose of the present paper is to extend these breakdown results for $A=(-\Delta)^p$ to any real $p\in [1,\tfrac{n}{2}+1)$, thereby answering an open question raised in~\cite{bauer2025breakdown}.  Our main result is the following theorem.
\begin{theorem}\label{maintheorem}
    Let $p\in \mathbb R$ with $1\le p<\tfrac{n}{2}+1$. Then there is radial initial data $u_0\in H^\infty(\mathbb{R}^n,\mathbb{R}^n)$ such that the corresponding radial solution to the $n$-dimensional EPDiff equation \eqref{eq:EPDiff} for the homogeneous Sobolev inertia operator $A=(-\Delta)^p$ has $C^1$ norm that blows up in finite time. 
\end{theorem}
We will establish this result via Theorem~\ref{breakdown_hyper}, which contains the observation that the proof of breakdown for integer-order homogeneous Sobolev operators in~\cite{bauer2025breakdown} does not actually use the fact that the order is an integer. The main novelty of this paper is the result in Proposition~\ref{prop:kernelexpression}, which allows us to apply Theorem~\ref{breakdown_hyper} to obtain the breakdown result of Theorem~\ref{maintheorem}. 

The remaining case for $(-\Delta)^p$ when $p\in (0,1)$ remains open. For $p\in [\tfrac{1}{2},1)$ the ODE comparison technique developed in \cite{bauer2024liouville,bauer2025breakdown} does not work since a required inequality becomes false, while for $p< \tfrac{1}{2}$ the equation is no longer a smooth ODE on a Banach space, and breakdown likely happens due to a pure PDE mechanism; see also the comments in~~\cite{bauer2025breakdown}.

\subsubsection*{Acknowledgements and AI statement}
MB was partially supported by NSF through grants 2426549  and 2526630 and
by the Binational Science Foundation (BSF). KH gratefully acknowledges the excellent working conditions and the stimulating research environment at the Hausdorff Research Institute for Mathematics in Bonn during the Dual Trimester Program “Geometric Statistics: theory, application, and computation” funded by the Deutsche Forschungsgemeinschaft (DFG, German Research Foundation) under Germany's Excellence Strategy -- EXC-2047/2 -- 390685813. SCP was partially supported by AMS-Simons grant \#288126 and PSC-CUNY grant \#GR-00017591. 

No generative AI was used in the course of this work.

\section{Background}
In this section, we present several results that build the basis for the desired blowup results. Most of the results in this section can be found verbatim in our previous article~\cite{bauer2025breakdown} which deals with the integer case $p\in\mathbb{N}$. We will thus state them mostly without proofs and refer the interested reader to the proofs in the aforementioned article. The crucial exception is the final result, Theorem~\ref{breakdown_hyper}, which presents a blowup result for kernels that are given by a certain hypergeometric function. We note, however, that while this result is not stated explicitly in~\cite{bauer2025breakdown}, it follows directly from there. 

We start by observing the following result that~\eqref{eq:EPDiff} admits radial solutions, i.e., radial initial data remains radial during the time evolution of the EPDiff equation.
\begin{lemma}[Radial solutions{~\cite[Lemma 2]{bauer2025breakdown}}]\label{lem:radial_solutions}
Let $U_0$ be a purely radial vector field. If $U_0=u_0(r)\partial_r$ is the initial velocity for a solution $U(t,r)$ of the EPDiff equation \eqref{eq:EPDiff} with $A=(-\Delta)^p$ defined on its maximal interval of existence $J$, then $U=u(t,r)\partial_r$ is a radial velocity field for each $t\in J.$ Moreover, the radial function $u$ satisfies the radial EPDiff equation 
\begin{equation}\label{mainomega}
\omega_t + u \omega_r + 2u_r \omega + \frac{n-1}{r} u \omega = 0,\qquad \Inertia U=\omega\partial_r.
\end{equation}
\end{lemma}
\begin{proof}
This follows directly from the corresponding result in~\cite{bauer2025breakdown} using that $\Inertia$ preserves radial vector fields.
\end{proof}
Next, we describe the blowup mechanism for the EPDiff equation. Recall that $U\colon[0,1]\times\mathbb{R}^n\to\mathbb{R}^n$ exists as long as $U$ remains spatially $C^1$, corresponding to the radial function $u(t,r)$ being $C^1$ in $r\ge0$ for each $t\in[0,T).$ We detect solution breakdown by showing that the radial Lagrangian flow $\gamma$ leaves the diffeomorphism group in finite time, which happens only when $u_r(t,r)$ blows up.
\begin{proposition}[Blowup Mechanism~{\cite[Lemma 3.7 ]{bauer2024liouville}}]\label{breakdownmech}
        Let us suppose that $u\colon[0,T)\times[0,\infty)\to\mathbb R$ is a classical solution to the radial EPDiff equation \eqref{mainomega} that vanishes as $r\to\infty.$ It then holds that:
    \begin{enumerate}
        \item The Lagrangian flow, defined by $\gamma_t(t,r)=u(t,\gamma(t,r))$ with $\gamma(0,r)=r$ exists on the same time interval as the solution $u$ and is $C^1$ in space and time. 
        \item If $\lim_{t\nearrow T}\gamma_r(t,r)=0$ for some $r\ge0$ and $T>0$, then $u$ cannot be extended as a $C^1$ solution to time $T$.
    \end{enumerate}
\end{proposition}

We continue by recalling the following particle trajectory formulation of the EPDiff equation, which we will use to derive the blowup result.
    \begin{proposition}[Particle Formulation~{\cite[Proposition 3.8]{bauer2024liouville}}]
  Suppose that the solution of $$\Inertia(u(r)\partial_r)=\omega(r)\partial_r$$  exists and is given by an integral formula of the form
    \begin{equation}\label{intform}
    u(t,r)=\int_0^r\delta(s,r)s^{n-1}\omega(t,s)\dd s+\int_r^\infty\delta(r,s)s^{n-1}\omega(t,s)\dd s,
    \end{equation}
    where the kernel $\delta$ is $C^1$ on $D = \{ (r,s) \, \vert\, \infty\ge s\ge r > 0\}\subset\mathbb{R}^2$. Let $u(t,r)$ be a solution of the radial EPDiff equation \eqref{mainomega} with $u(0,r)=u_0(r)$. If $z_0(r):=r^{n-1}\omega_0(r)$, then the flow $\gamma(t,r)$ satisfies
    \begin{equation}\label{gamma}
        \frac{\partial\gamma}{\partial t}(t,r)=\int_0^r\frac{\delta(\gamma(t,s),\gamma(t,r))}{\gamma_s(t,s)}z_0(s)\dd s+\int_r^\infty\frac{\delta(\gamma(t,r),\gamma(t,s))}{\gamma_s(t,s)}z_0(s)\dd s.
    \end{equation}
\end{proposition}
Our blowup proof will then be based on the subsequent blowup result for hypergeometric kernels. Throughout, we will denote the hypergeometric function ${}_2F_1$ simply by $F$.
\begin{theorem}[Blowup for Hypergeometric Kernels]\label{breakdown_hyper}
Let $1\leq p< \frac{n}{2}+1$. Assume that the radial solution kernel $\delta$ for $\Inertia$ from~\eqref{intform} is of the form
\begin{equation}\label{deltahypergeom}
\delta(r,s)= C r s^{2p-n-1} \, F\left(1-p, \tfrac{n}{2}+1-p; \tfrac{n}{2}+1; \tfrac{r^2}{s^2}\right),
\end{equation}
where $C=C(p,n)>0$ is a constant.

Then there exists a smooth initial condition $u_0$ where the $r$-derivative $\gamma_r(t,r)$ of the corresponding solution $\gamma(t,r)$  reaches zero in finite time $T$ and thus the $C^1$ norm of $u(T,\cdot)$ blows up  in the sense of Proposition~\ref{breakdownmech}.
\end{theorem}
\begin{proof}
Although this result is not directly stated in~\cite{bauer2025breakdown} it follows directly from the analysis therein: by investigating the proof of \cite[Theorem~12]{bauer2025breakdown}, one observes that it is shown in~\cite{bauer2025breakdown} that $\delta$ is exactly of this form for any inertia operator that is an integer power of the Laplacian and that such $\delta$ satisfies the condition of the blowup criterion~\cite[Theorem 7]{bauer2025breakdown}. While the derivation of the kernel formula presented there heavily relies on the fact that $p$ is an integer, the subsequent proof that such $\delta$ satisfies the blowup criterion is based on elementary identities for hypergeometric functions and does not make use of the integer assumption. 
\end{proof}

\begin{remark}
   Note that in dimension $n=1$ the hypergeometric function appearing in \eqref{deltahypergeom} simplifies to  
\begin{equation}\label{hypergeom1d}
    F\left(1-p, \tfrac{3}{2}-p; \tfrac{3}{2}; z^2\right) = \frac{(1+z)^{2p-1} - (1-z)^{2p-1}}{2(2p-1)z}\quad\text{for}\quad p\ne \frac{1}{2}.
\end{equation}
 The reason for this is essentially the fact that when $n\ge 2$ we have to integrate over the sphere $S^{n-1}$, while when $n=1$ we just have to add the two points of $S^0$, as in Proposition \ref{propn:ex4delta}.
\end{remark}

\section{Kernel of fractional Laplacian on radial vector fields}\label{sec:radialkernels}
In order to apply Theorem~\ref{breakdown_hyper} to prove blowup of the non-integer order EPDiff equation~\eqref{mainomega} it only remains to etablish that the kernel $\delta$ is given by the same hypergeometric function also when $p$ is non-integer. This is the content of the present section. 

Let $U$ and $V$ be vector fields and assume that the solution to $V=\Inertia U$ is given by the integral formula 
\begin{equation}\label{operator_vectors} 
U(\mathbf{x}) = \int_{\mathbb{R}^n} \kernie\big( \lvert \mathbf{x} - \mathbf{y}\rvert\big) V(\mathbf{y}) \dd\mathbf{y},
\end{equation}
with the integral being interpreted componentwise. We note that a vector field $V$ is radial if and only if for any rotation $Q\in SO(n)$ it is true that $V(Q \mathbf{y}) = QV(\mathbf{y})$. Hence, if $V$ is radial, then $U$ defined by \eqref{operator_vectors} will satisfy 
\begin{align*} 
U(Q\mathbf{x}) &= \int_{\mathbb{R}^n} \kernie\big( \lvert Q\mathbf{x}-\mathbf{y}\rvert\big) V(\mathbf{y}) \dd\mathbf{y} \\
&= \int_{\mathbb{R}^n} \kernie\big( \lvert Q\mathbf{x}-Q\mathbf{z}\rvert\big) V(Q\mathbf{z}) \, \Jac(Q) \dd\mathbf{z} \\
&= \int_{\mathbb{R}^n} \kernie\big( \lvert \mathbf{x}-\mathbf{z}\rvert\big) Q V(\mathbf{z}) \dd\mathbf{z} \\
&= Q\int_{\mathbb{R}^n} \kernie\big( \lvert \mathbf{x}-\mathbf{z}\rvert\big) V(\mathbf{z}) \dd\mathbf{z}\\
&= QU(\mathbf{x}).
\end{align*}
It follows that the vector field $U$ is also radial.

We further observe that a radial vector field is determined by a radial function via 
$$ U(\mathbf{x}) = \frac{u(\lvert \mathbf{x}\rvert)}{\lvert \mathbf{x}\rvert} \, \mathbf{x},$$
where $U$ is a smooth vector field on $\mathbb{R}^n$ if and only if the one-variable function $u$ extends smoothly to an \emph{odd} function on $\mathbb{R}$. This matches notation in our previous work.

\begin{proposition}\label{propn:ex4delta}
    Suppose $V$ is a radial vector field written in the form 
     $V(\mathbf{y}) = v(s) \mathbf{y}/s$ with  $s = \lvert \mathbf{y}\rvert$.
    Then $U$ defined by \eqref{operator_vectors} is also radial and given by $U(\mathbf{x}) = u(r) \mathbf{x}/r$ for $r=\lvert \mathbf{x}\rvert$, for the odd functions $u$ and $v$ related by 
   $$ u(r) = \int_0^{\infty} \delta(r,s) s^{n-1} v(s) \dd s,$$
   where the radial vector field operator $\delta$ is given by, for $r,s>0$,
   \begin{equation}\label{deltavectors} \delta(r,s) = 
   \begin{cases}
   k(\lvert r-s\rvert) - k(r+s) &\text{if } n=1,\\[0.5em]
   \displaystyle{\frac{2\pi^{(n-1)/2}}{\Gamma(\frac{n-1}{2})} \int_0^{\pi} \kernie\left( \sqrt{r^2+s^2-2rs \cos{\theta}}\right) \cos{\theta} \sin^{n-2}{\theta} \dd\theta} &\text{if }n\geq 2.
   \end{cases}
      \end{equation}
\end{proposition}

\begin{proof}
We first consider $n\ge 2$. As shown above, if $V$ is radial then so is $U$ determined by \eqref{operator_vectors} and hence, the form of $U$ and $V$ is indeed given in terms of odd functions $u$ and $v$ of one variable. 
We may determine the function $u$ via $u(r) = U(r \mathbf{e}_1)\cdot \mathbf{e}_1$, where $\mathbf{e}_1 =(1,0,\ldots,0)\in\mathbb{R}^n$ is a convenient but arbitrary unit vector.
From the integral formula~\eqref{operator_vectors}, we obtain
\begin{equation}\label{operator_vector_comp}
    u(r) = \int_{\mathbb{R}^n} \kernie\left( \lvert r\mathbf{e}_1 - \mathbf{y}\rvert \right) v(\lvert \mathbf{y}\rvert) \frac{\mathbf{y}\cdot \mathbf{e}_1}{\lvert \mathbf{y}\rvert} \dd\mathbf{y}.
\end{equation}
Any vector $\mathbf{y}\in\mathbb{R}^n$ can be decomposed uniquely as $$\mathbf{y} = s \cos{\theta} \mathbf{e}_1 + s \sin{\theta} \mathbf{w}, \quad  \mathbf{w}\cdot \mathbf{e}_1 = 0, \quad \theta\in [0,\pi], \quad s>0, \quad \mathbf{w}\in S^{n-2}.$$ We then have $$ \frac{\mathbf{y}\cdot \mathbf{e}_1}{\lvert \mathbf{y}\rvert} = \cos{\theta},$$
while
$$\lvert r\mathbf{e}_1-\mathbf{y}\rvert = \big\lvert (r-s\cos{\theta}) \mathbf{e}_1 + s\sin{\theta} \, \mathbf{w}\big\rvert = \sqrt{r^2 + s^2 - 2rs \cos{\theta}}.$$ Meanwhile, the volume element written in these spherical coordinates is given by 
$$ \db\mathbf{y} = s^{n-1} \sin^{n-2}{\theta} \dd A_{n-2},$$
where $\db A_{n-2}$ is the volume element on the sphere $S^{n-2}$. The above integral then becomes 
\begin{align*}    
u(r) &= \int_0^{\infty} \int_0^{\pi} \int_{S^{n-2}} \kernie\left(\sqrt{ r^2+s^2 - 2rs \cos{\theta}}\right) v(s) \cos{\theta} \, s^{n-1} \sin^{n-2}{\theta} \dd A_{n-2} \dd\theta\dd s\\
    &= \vol(S^{n-2}) \int_0^{\infty} \int_0^{\pi} \kernie\left(\sqrt{ r^2+s^2 - 2rs \cos{\theta}}\right) v(s) s^{n-1} \cos{\theta} \sin^{n-2}{\theta} \dd\theta\dd s \\
    &= \int_0^{\infty} \delta(r,s) v(s) s^{n-1} \dd s,
\end{align*}
with $\delta$ indeed given by \eqref{deltavectors}.

In the one-dimensional case, we have
\begin{displaymath}
    U(x) = \int_{\mathbb{R}} \kernie\big( \lvert x-y\rvert\big) V(y) \dd y,
\end{displaymath}
for radial vector fields $U$ and $V$ on $\mathbb{R}$, which then simply coincide with their corresponding odd functions $u$ and $v$, respectively. We deduce
\begin{align*}
    u(r)
    &= \int_{\mathbb{R}} \kernie\left( \lvert r-s\rvert\right) v(s) \dd s\\
    &= \int_0^{\infty}\kernie\left( \lvert r-s\rvert\right) v(s) \dd s
       +\int_{-\infty}^0\kernie\left( \lvert r-s\rvert\right) v(s) \dd s\\
    &= \int_0^{\infty}\kernie\left( \lvert r-s\rvert\right) v(s) \dd s
       -\int_0^{\infty}\kernie\left( \lvert r+s\rvert\right) v(s) \dd s\\
    &= \int_0^{\infty}\left(\kernie\left( \lvert r-s\rvert\right) -\kernie\left( \lvert r+s\rvert\right) \right)v(s) \dd s,
\end{align*}
which yields the claimed result.
\end{proof}

We now compute $\delta$ corresponding to the homogeneous Sobolev inertia operator $A=(-\Delta)^p$ for $0< p<\frac{n}{2}+1$. For this we use the known expression for the associated kernel $k$, collected in the following lemma.
\begin{lemma}[{\cite[(10.11)]{wendland} and \cite[Section~4]{Abatangelo2021}}]\label{fundamentalsolution} 
For any $p>0$ and radial coordinate $t>0$, the kernel for $(-\Delta)^p$ is given by
\begin{displaymath}
    k(t)=
    \begin{cases}
        C_{n,p} t^{2p-n} & \text{if } p-\frac{n}{2}\not\in\N_0,\\
        C_{n,p} t^{2p-n} \log(t) & \text{if } p-\frac{n}{2}\in\N_0,
    \end{cases}
\end{displaymath}
where
\begin{displaymath}
    C_{n,p}=
    \begin{cases}
        \dfrac{\Gamma(\tfrac{n}{2}-p)}{2^{2p} \pi^{n/2} \Gamma(p)} & \text{if } p-\frac{n}{2}\not\in\N_0,\\[1em]
        \dfrac{(-1)^{p+1-n/2}}{2^{2p-1}(p-\frac{n}{2})!\,\pi^{n/2}\Gamma(p)} & \text{if } p-\frac{n}{2}\in\N_0.
    \end{cases}
\end{displaymath}
\end{lemma}
Using the expression for $\delta$ obtained in Proposition~\ref{propn:ex4delta}, we derive the following result, which shows that the formula for $\varphi$ as obtained for integer $p$ in~\cite{bauer2025breakdown} holds also in the non-integer case.  
\begin{proposition}\label{prop:kernelexpression}
    For the homogeneous Sobolev inertia operator $(-\Delta)^p$ and for $0<p<\tfrac{n}{2}+1$, we have that, with $s>r$,
    \begin{equation}\label{eq:varphi_previous}
  \delta(r,s) = \frac{2^{1-2p} \Gamma(\tfrac{n}{2}+1-p)}{\Gamma(\tfrac{n}{2}+1)\Gamma(p)}\, rs^{2p-n-1} \, F\left(1-p, \tfrac{n}{2}+1-p; \tfrac{n}{2}+1; \tfrac{r^2}{s^2}\right). 
    \end{equation}
\end{proposition}
\begin{proof}
    We start with the case where $n\geq 2$ and $0<p<\frac{n}{2}$, which ensures that $p-\tfrac{n}{2}\notin \mathbb{N}_0$ to get a simpler kernel in Lemma \ref{fundamentalsolution}. Using the expression~\eqref{deltavectors} in Proposition~\ref{propn:ex4delta} together with the change of variables $\theta = 2\arctan{\sqrt{\frac{x}{1-x}}}$ for $x\in[0,1]$, which is equivalent to $x = \sin^2{\tfrac{\theta}{2}}$, we obtain
    \begin{align*}
        \delta(r,s)
        &= \frac{2\pi^{(n-1)/2}}{\Gamma(\tfrac{n-1}{2})} \int_0^{\pi} \kernie\left( \sqrt{r^2+s^2-2rs \cos{\theta}}\right) \cos{\theta} \sin^{n-2}{\theta} \dd\theta\\
        &= \frac{2\pi^{(n-1)/2}}{\Gamma(\tfrac{n-1}{2})}\dfrac{\Gamma(\tfrac{n}{2}-p)}{2^{2p} \pi^{n/2} \Gamma(p)}\int_0^1\left((r-s)^2+4rsx\right)^{p-n/2}(1-2x)2^{n-2}x^{n/2-3/2}(1-x)^{n/2-3/2}\dd x\\
        &= \frac{2^{n-2p-1}\Gamma(\tfrac{n}{2}-p)}{\sqrt{\pi}\,\Gamma(\tfrac{n-1}{2})\Gamma(p)}|r-s|^{2p-n}\int_0^1(1-2x)x^{n/2-3/2}(1-x)^{n/2-3/2}\left(1+\frac{4rsx}{(r-s)^2}\right)^{p-n/2}\dd x.
    \end{align*}
    Applying Euler’s integral formula for the hypergeometric function (Theorem 2.2.1 in \cite{andrews1999special}), namely,
    \begin{displaymath}
        F(a,b;c;z)=\frac{\Gamma(c)}{\Gamma(b)\Gamma(c-b)}\int_0^1 x^{b-1}(1-x)^{c-b-1}(1-zx)^{-a}\dd x,
    \end{displaymath}
    valid for $|z|<1$ provided that $\operatorname{Re}(c)>\operatorname{Re}(b)>0$, we can split the above integral and write
    \begin{align*}
        &\int_0^1(1-2x)x^{n/2-3/2}(1-x)^{n/2-3/2}\left(1+\frac{4rsx}{(r-s)^2}\right)^{p-n/2}\dd x\\
        &\qquad=\frac{\Gamma(\tfrac{n-1}{2})^2}{\Gamma(n-1)} F\left(\tfrac{n}{2}-p,\tfrac{n-1}{2};n-1;-\tfrac{4rs}{(r-s)^2}\right)-\frac{2\Gamma(\tfrac{n-1}{2})\Gamma(\tfrac{n+1}{2})}{\Gamma(n)}F\left(\tfrac{n}{2}-p,\tfrac{n+1}{2};n;-\tfrac{4rs}{(r-s)^2}\right).
    \end{align*}
    The recurrence relation for the Gamma function shows that
    \begin{displaymath}
        \frac{2\Gamma(\tfrac{n-1}{2})\Gamma(\tfrac{n+1}{2})}{\Gamma(n)}
        =\frac{2\left(\tfrac{n-1}{2}\right)\Gamma(\tfrac{n-1}{2})^2}{(n-1)\Gamma(n-1)}
        =\frac{\Gamma(\tfrac{n-1}{2})^2}{\Gamma(n-1)}.
    \end{displaymath}
    The contiguous relations from~\cite{NIST:DLMF}, see also~\cite[Formula 9.137.11]{gradshteyn2014table}, imply
    \[F(a,b;c-1;z)-F(a,b+1;c;z)=-\frac{a(c-b-1)}{c(c-1)}zF(a+1,b+1;c+1;z),\]
    which gives
    \begin{align*}
        &F\left(\tfrac{n}{2}-p,\tfrac{n-1}{2};n-1;-\tfrac{4rs}{(r-s)^2}\right)-F\left(\tfrac{n}{2}-p,\tfrac{n+1}{2};n;-\tfrac{4rs}{(r-s)^2}\right)\\
        &\qquad=\frac{4rs\left(\tfrac{n}{2}-p\right)}{2n(r-s)^2}F\left(\tfrac{n}{2}+1-p,\tfrac{n+1}{2};n+1;-\tfrac{4rs}{(r-s)^2}\right).
    \end{align*}
    Putting everything together, we get
    \begin{align*}
        \delta(r,s)
        &= \frac{2^{n-2p-1}\Gamma(\tfrac{n}{2}-p)}{\sqrt{\pi}\,\Gamma(\tfrac{n-1}{2})\Gamma(p)}|r-s|^{2p-n}\int_0^1(1-2x)x^{n/2-3/2}(1-x)^{n/2-3/2}\left(1+\frac{4rsx}{(r-s)^2}\right)^{p-n/2}\dd x\\
        &= \frac{2^{n-2p+1}\Gamma(\tfrac{n}{2}+1-p)\Gamma(\tfrac{n+1}{2})}{\sqrt{\pi}\,\Gamma(n+1)\Gamma(p)}rs|r-s|^{2p-n-2}F\left(\tfrac{n}{2}+1-p,\tfrac{n+1}{2};n+1;-\tfrac{4rs}{(r-s)^2}\right).
    \end{align*}
    By Legendre's duplication formula, we have
    \begin{displaymath}
        2^n \Gamma(\tfrac{n+1}{2}) \Gamma(\tfrac{n}{2}+1) = \sqrt{\pi}\,\Gamma(n+1),
    \end{displaymath}
    which implies
    \begin{displaymath}
        \frac{2^{n-2p+1}\Gamma(\tfrac{n}{2}+1-p)\Gamma(\tfrac{n+1}{2})}{\sqrt{\pi}\,\Gamma(n+1)\Gamma(p)}
        =\frac{2^{1-2p}\Gamma(\tfrac{n}{2}+1-p)}{\Gamma(\tfrac{n}{2}+1)\Gamma(p)},
    \end{displaymath}
    and, therefore,
    \begin{equation}\label{eq:hypergeodelta}
        \delta(r,s)
        = \frac{2^{1-2p}\Gamma(\tfrac{n}{2}+1-p)}{\Gamma(\tfrac{n}{2}+1)\Gamma(p)}rs|r-s|^{2p-n-2}F\left(\tfrac{n}{2}+1-p,\tfrac{n+1}{2};n+1;-\tfrac{4rs}{(r-s)^2}\right).
    \end{equation}
    It remains to show that, for $s>r$,
\[ (s-r)^{2p-n-2} F\left(\tfrac{n}{2}+1-p, \tfrac{n+1}{2}; n+1; -\tfrac{4rs}{(s-r)^2}\right) = s^{2p-n-2} \, F\left(1-p, \tfrac{n}{2}+1-p; \tfrac{n}{2}+1; \tfrac{r^2}{s^2}\right).\]
Defining $z:=-r/s$, this is equivalent to, for $0<z<1$,
\[
(1+z)^{2p-n-2} F\left(\tfrac{n}{2}+1-p, \tfrac{n+1}{2}; n+1; \tfrac{4z}{(1+z)^2}\right) =  F\left(1-p, \tfrac{n}{2}+1-p; \tfrac{n}{2}+1; z^2\right),
\]
which is precisely \cite[Formula 9.134.3]{gradshteyn2014table} with $\alpha = \tfrac{n}{2}+1-p, \beta = \tfrac{n+1}{2}$ and noting that $F$ is symmetric in its first two arguments.
    
 Next, we consider the range $n\geq 2$ and $\frac{n}{2}\leq p<\frac{n}{2}+1$. We first note that the case $n=2$ and $p=\frac{n}{2}=1$ was treated in~\cite{bauer2024liouville}. The remaining cases follow by the result just established for $p<\frac{n}{2}$ in conjunction with the inductive argument provided by~\cite[Proposition 19]{bauer2025breakdown}, in which the inductive parameter does not need to be an integer. Specifically, take $p\in\left[\frac{n}{2},\frac{n}{2}+1\right)$ and let $\ell=p-1>0$. Then $\ell\in \left[\frac{n}{2}-1,\frac{n}{2} \right)$, so the result for this $\ell$ holds by the above argument. By the aforementioned inductive argument, we obtain the result for $\ell+1=p<\frac{n}{2}+1$. If one attempts to perform an additional round of induction, it would give $\ell+2=p+1\in\left[\frac{n}{2}+1,\frac{n}{2}+2\right)$, but, as shown in~\cite{bauer2025breakdown}, this leads to blowup of the boundary term of a certain integral unless $p<\tfrac{n}{2}$, which is not satisfied for the chosen $p$. Specifically, the inductive step $\delta_{p+1}=\delta_p\convolve\delta_1$ leads to the integral

 \begin{align*}
    \frac{\Constanta(p,n)}{2n} \, r^{2p-n} \int_0^{r^2/s^2} z^{b-2} F(a,b;c;z) \dd z &= 
    \frac{\Constanta(p,n)}{2n(b-1)} \, r^{2p-n} z^{b-1} F(a,b-1;c;z) \Big|_{z=0}^{r^2/s^2},
\end{align*}
where $\Constanta(p,n)$ is a constant depending only on $p$ and $n$, and $a=1-p$, $b=\tfrac{n}{2}+1-p$, $c=\tfrac{n}{2}+1$.
From this, one can see that $b-1=\tfrac{n}{2}-p>0$ is needed to ensure $z^{b-1} F(a,b-1;c;z)\to 0$ as $z\to 0.$
 
    It remains to consider the case $n=1$ and $0<p<\tfrac{n}{2}+1=\tfrac{3}{2}$.
    By Proposition~\ref{propn:ex4delta}, we have
    \begin{displaymath}
        \delta(r,s)
        =k(|r-s|)-k(r+s),
    \end{displaymath}
    which together with $\Gamma(\tfrac{1}{2})=\sqrt{\pi}$ yields via Lemma~\ref{fundamentalsolution} the expression
    \begin{displaymath}
        \delta(r,s)=
        \begin{cases}
            \displaystyle{\frac{\Gamma(\frac{1}{2}-p)}{2^{2p} \sqrt{\pi}\, \Gamma(p)}
            \left(|r-s|^{2p-1}-(r+s)^{2p-1}\right)} &\text{if }p\not=\frac{1}{2},\\[1em]
            \displaystyle{\frac{1}{\pi}
            \left(\log(r+s)-\log|r-s|\right)} &\text{if }p=\frac{1}{2}.
        \end{cases}
    \end{displaymath}
    Since $(r-s)^2+4rs=(r+s)^2$, standard calculus shows that the above can be rewritten compactly as, for $0<p<\tfrac{3}{2}$,
    \begin{align*}
        \delta(r,s)
        &=\frac{2^{2-2p}\Gamma(\frac{3}{2}-p)}{\sqrt{\pi}\, \Gamma(p)}rs
        \int_0^1\left((r-s)^2+4rsx\right)^{p-3/2}\dd x\\
        &=\frac{2^{2-2p}\Gamma(\frac{3}{2}-p)}{\sqrt{\pi}\, \Gamma(p)}rs
        |r-s|^{2p-3}\int_0^1\left(1+\frac{4rsx}{(r-s)^2}\right)^{p-3/2}\dd x.
    \end{align*}
    By applying Euler’s integral formula for the hypergeometric function once more, we obtain
    \begin{displaymath}
        \delta(r,s)
        =\frac{2^{1-2p}\Gamma(\tfrac{3}{2}-p)}{\Gamma(\tfrac{3}{2})\Gamma(p)}rs|r-s|^{2p-3}
        F\left(\tfrac{3}{2}-p,1;2;-\tfrac{4rs}{(r-s)^2}\right),
    \end{displaymath}
    which is precisely~\eqref{eq:hypergeodelta} with $n=1$. Thus, repeating the previous argument completes the proof.
\end{proof}

\begin{remark}
    Lemma \ref{fundamentalsolution} involves an operator which, in principle, makes sense for any $p>0$. When $p<\tfrac{n}{2}+1$, this operator represents the fundamental solution to the operator $(-\Delta)^p$ for $p>0$. However, for larger $p$, the equation $(-\Delta)^pU=V$ does not have a unique classical solution for smooth decaying vector fields $V$ on $\mathbb{R}^n$. To obtain a unique bounded solution on this function space, one must impose certain decay conditions which yield the additional constraint that $p<\tfrac{n}{2}+1$, see~\cite{bauer2024liouville} for additional details on this point.
\end{remark}

From here, the proof of our main result is immediate.
\begin{proof}[Proof of Theorem~\ref{maintheorem}]
By Theorem~\ref{prop:kernelexpression}, the operator $\delta$ has the form as required in Theorem~\ref{breakdown_hyper}, which concludes the proof. 
\end{proof}

We end by commenting on an alternative approach to proving Theorem~\ref{maintheorem} that instead relies on the lemma below. Recall that if $L$ is a Fourier multiplier with symbol $m(\xi)\ge0,$ then fractional powers of $L$ can be defined by 
    \[\widehat{L^sf}(\xi)=m(\xi)^s\hat{f}(\xi),\qquad s\in\mathbb{R}.\]

\begin{lemma}\label{lem:semigroup}
   Suppose that there exists a family of kernels $\{\varphi_p\}_{p>0}$ continuous in $p$ such that 
   \[\varphi_p\convolve \varphi_q=\varphi_{p+q},\] 
   where $\varphi_p$ for $p\in\mathbb{N}$ is the Green function for the Fourier multiplier $L^p$. Then $\varphi_s$ is the Green function for $L^s$ when $s\in\mathbb{R}_{\ge0}$. 
\end{lemma}

\begin{proof}
    For $p\in\mathbb{N}$, the Fourier transform of $L^p\varphi_p=\delta$ and the definition of $L^p$ immediately give $\hat{\varphi}_p(\xi)=m(\xi)^{-p}.$ By the convolution semigroup property, we have $\hat{\varphi}_p=(\hat{\varphi}_{p/\ell})^\ell$
    for any $\ell\in\mathbb{N}$ which implies 
    \[\hat{\varphi}_{p/\ell}=m(\xi)^{-p/\ell}.\]
    This yields the desired result when $s\in\mathbb{Q}_{\ge0}$ since 
    \[\widehat{L^{p/\ell}\varphi_{p/\ell}}(\xi)=m(\xi)^{p/\ell}\hat{\varphi}_{p/\ell}(\xi)=m(\xi)^{p/\ell}m(\xi)^{-p/\ell}=1.\]
    By continuity of the kernels in the parameter $p>0$, the claimed result follows.
\end{proof}

Using the explicit expression in \eqref{hypergeom1d}, it is relatively straightforward to establish the semigroup property of Lemma~\ref{lem:semigroup} in dimension $n=1$ with the help of the convolution theorem. This approach may also work in higher dimensions.

\bibliographystyle{abbrv}
\bibliography{refs1}

\end{document}